\documentclass[12pt]{article}
\usepackage{latexsym,amsfonts,amssymb,mathrsfs,float}
\usepackage{dsfont}
\usepackage{amsthm}
\usepackage[numbers]{natbib}
\usepackage{amsmath}
\usepackage{indentfirst}
\usepackage{bbm}
\usepackage{ulem}
\usepackage{color}
\usepackage{colordvi,multicol}
\allowdisplaybreaks
\numberwithin{equation}{section}

\usepackage{hyperref}
\hypersetup{colorlinks=true,linkcolor=blue,citecolor=blue,urlcolor=blue}

\newtheorem{theorem}{Theorem}[section]
\newtheorem{lemma}[theorem]{Lemma}

\newtheorem{remark}[theorem]{Remark}

\newcommand{\T}{\mathbb{T}_2}

\newcommand{\Z}{\mathbb{Z}}
\newcommand{\F}{\mathcal{F}}
\newcommand{\1}{\mathbf{1}}
\newcommand{\Pbb}{\mathbb{P}}
\newcommand{\Ebb}{\mathbb{E}}

\begin{document}
%%\title{Favorite Sites for Random Walks on the Binary Tree}
\title{Favorite Sites for Random Walks on a Binary Tree}
\author{  Guang-Shuo Zhou and Ze-Chun Hu\footnote{Corresponding author}\\ \\
{\small  College of Mathematics, Sichuan  University,  Chengdu 610065, China}\\
{\small zhgsh3363@163.com, zchu@scu.edu.cn}}
\date{}
\maketitle
\noindent{\bf Abstract:}\quad
%%We study the number of
In this paper, we study favorite sites (or most visited sites) of a nearest-neighbour random walk
%% on the rooted binary tree.
on a rooted infinite binary tree. If the walk is at the root, then it moves to one of the two children with  probability 1/2, otherwise it moves to its parent with probability $\alpha$ $(0<\alpha\leq 1)$, and to one of the two children with probability $(1-\alpha)/2$.
Denote by $\mathcal{A}(n)$ the set of favorite sites at time $n$, and by $\#\mathcal{A}(n)$ its cardinality. Let the random walk start from the root of the binary tree. We mainly prove that almost surely,
\begin{eqnarray*}
\limsup_{n\to\infty}\#\mathcal{A}(n)=\left\{
\begin{array}{cl}
\infty& \mbox{if}\quad 0<\alpha<\frac{1}{2},\\
3&\mbox{if}\quad \alpha=\frac{1}{2},\\
1& \mbox{if}\quad \frac{1}{2}<\alpha\leq 1,
\end{array}
\right.
\end{eqnarray*}
among other things.

%We prove that every positive integer occurs infinitely
%often as the number of favorite sites when $0<\alpha<1/2$.
%At $\alpha=1/2$, the favorite sites eventually lie among the root and
%its two children, and all three are simultaneously favorite infinitely
%often. For $1/2<\alpha\le1$, the root is eventually the unique favorite
%site.


\section{Introduction and main results}\label{sec:1}

Let $\T$ be an infinite binary tree rooted at $o$.
For $x\in\T$, write $x_1,x_2$ for its children, $\T(x)$ for its descendant subtree, and $\overleftarrow x$ for its parent when $x\ne o$. Fix $\alpha\in(0,1]$ and  set $\beta:=1-\alpha$.  Suppose that $X=(X_n)_{n\ge0}$ is a nearest-neighbour random walk with transition probabilities
\begin{equation}\label{eq:1.1}
\begin{aligned}
&P(x,\overleftarrow x)=\alpha,\quad P(x,x_i)=\frac{\beta}{2},\quad \forall x\ne o,\quad i=1,2,\\
&P(o,o_i)=\frac{1}{2},\quad i=1,2.
\end{aligned}
\end{equation}
The random walk (Markov chain) is irreducible for $0<\alpha<1$. It is transient for $0<\alpha<1/2$, null recurrent for $\alpha=1/2$, and  positive recurrent for $1/2<\alpha<1$.  The case that $\alpha=1$ is trivial and in this case the walk started at $o$ stays in $\{o,o_1,o_2\}$. Write $\mathbb{P}_x$ and $\mathbb{E}_x$ for the law and expectation of $X$ started at $x$, respectively.  Set
$\Pbb:=\mathbb{P}_o$, $\Ebb:=\mathbb{E}_o$ for simplicity. Throughout, ``i.o.'' means infinitely often.

Define local times and the maximal local time by
\begin{equation}\label{eq:1.2}
\xi(x,n):=\sum_{j=0}^n\1_{\{X_j=x\}},\quad
\xi^*(n):=\max_{x\in\T}\xi(x,n).
\end{equation}
The set of favorite sites at time $n$ is
$$
\mathcal{A}(n):=\{x\in\T:\xi(x,n)=\xi^*(n)\}.
$$
In this paper, we focus on the asymptotic behavior of $\#\mathcal{A}(n)$,  where $\#$ denotes the cardinality.

The study on the number of favorite sites went back to
Erd\H{o}s and R\'ev\'esz~\cite{ER1984,ER1987}.
For simple symmetric random walk on $\Z^d$ with $d\ge3$, they proved in \cite{ER1991}  that $\#\mathcal{A}(n)=k$ i.o. for every $k\ge1$, almost surely (a.s.), which is equivalent to $\limsup_{n\to\infty}\#\mathcal{A}(n)=\infty$ a.s..
For $d=1$, T\'oth and Werner~\cite{TW1997} proved that there are at most three favorite edges eventually a.s.. T\'oth~\cite{T2001} then proved that
$\limsup_{n\to\infty}\#\mathcal{A}(n)\le3$ a.s., and Ding and Shen~\cite{DS2018} proved that the equality holds a.s..
Hao et al.~\cite{HHMS2026} proved that three favorite edges occur infinitely often a.s.. For $d=2$, Hao et al.~\cite{HLOZ2026} proved that
$\limsup_{n\to\infty}\#\mathcal{A}(n)=3$ a.s.. For asymmetric simple random walk on $\Z$, Zhou et al.~\cite{ZHS2025} proved that $\limsup_{n\to\infty}\#\mathcal{A}(n)=\infty$ a.s..
%%$\#\mathcal{A}(n)=k$ i.o. for every $k\ge1$, almost surely.
Hu et al.~\cite{HSZZ2026} extended this result to more general transient random walks on $\Z$.

For randomly biased walks on supercritical Galton--Watson trees, Hu and Shi~\cite{HS2015} proved, under their boundary and integrability assumptions, that the favorite set is contained in a finite random set with probability tending to one. For a class of null-recurrent randomly biased walks,
Chen et al.~\cite{CRH2018} proved that the favorite set eventually lies in a finite random set and has at most three elements a.s.. Both results are under the annealed law conditioned on non-extinction.

%%Our results for the transition rule~\eqref{eq:1.1} are as follows.

In this paper, we study favorite sites of the random walk $(X_t)_{t\geq 0}$ defined on a rooted infinite binary tree with the root $o$
 and the transition probabilities \eqref{eq:1.1}. The main results are as follows.

\begin{theorem}\label{thm:1.1}
If $0<\alpha<1/2$, then for every integer $k\ge1$,
\begin{equation}\label{eq:1.3}
\Pbb\left(\#\mathcal{A}(n)=k\ \mathrm{i.o.}\right)=1.
\end{equation}
In particular,
$$\limsup_{n\to\infty}\#\mathcal{A}(n)=\infty\  \Pbb\text{-a.s.}.$$
\end{theorem}

\medskip

\begin{theorem}\label{thm:1.2}
If $\alpha=1/2$, then almost surely,
\begin{equation}\label{eq:1.4}
\mathcal{A}(n)\subseteq\{o,o_1,o_2\}\quad\text{eventually},
\quad
\mathcal{A}(n)=\{o,o_1,o_2\}\quad\mathrm{i.o.}.
\end{equation}
In particular,
\begin{equation}\label{eq:1.5}
\limsup_{n\to\infty}\#\mathcal{A}(n)=3
\ \Pbb\text{-a.s.}.
\end{equation}
\end{theorem}

\medskip

\begin{theorem}\label{thm:1.3}
If $1/2<\alpha\le1$, then
\begin{equation}\label{eq:1.6}
\Pbb\left(\mathcal{A}(n)\ne\{o\}\ \mathrm{i.o.}\right)=0.
\end{equation}
Moreover,
\begin{equation}\label{eq:1.7}
\lim_{n\to\infty}\#\mathcal{A}(n)=1,\quad \lim_{n\to\infty}\frac{\xi^*(n)}{n}=\frac{2\alpha-1}{2\alpha}\quad  \Pbb\text{-a.s.}.
\end{equation}
\end{theorem}

\medskip

The proofs of Theorems \ref{thm:1.1}, \ref{thm:1.2} and \ref{thm:1.3} will be given in next section.

%-------------------
%
%In the transient case, we adapt the construction of Hu et al. \cite[Section~2.1]{HSZZ2026}. After establishing finiteness of the level times, we construct ties by preventing revisits to vertices that have reached
%the prescribed level. The probability of remaining strictly deeper than the current vertex is at least $1-2\alpha$, giving a conditional lower bound uniform in the level.
%L\'evy's zero--one law then yields infinitely many occurrences of any prescribed number of favorite sites.
%
%
%In the positive recurrent case, the invariant distribution has a unique maximum at $o$. The ergodic theorem and uniform convergence of the normalized local times imply that $o$ is eventually the unique favorite site.
%
%--------------
%

\section{Proofs of Theorems \ref{thm:1.1}, \ref{thm:1.2} and \ref{thm:1.3}}

%%In this section, we give the proofs of Theorems \ref{thm:1.1}, \ref{thm:1.2} and \ref{thm:1.3}.
At first, we give some notations.  Define the natural filtration  by
$$
\F_n:=\sigma(X_0,\ldots,X_n),\quad
\F_\infty:=\sigma\left(\cup_{n\ge0}\F_n\right).
$$
 For any $x\in\T$, write
$$
H_x:=\inf\{n\ge0:X_n=x\},\quad
H_x^+:=\inf\{n\ge1:X_n=x\},
$$
 for the first entrance time and first hitting time of $\{x\}$,
 respectively. Hereafter, $\inf\varnothing:=\infty$. For the root $o$, set
$$
\tau_0:=0,\quad
\tau_{j+1}:=\inf\{n>\tau_j:X_n=o\},\quad \forall j\ge0.
$$
Then  $\tau_1=H_o^+$.

Let $d(x,y)$ denote the graph distance between $x,y\in\T$.
For $z\in\T$ and an integer $b\ge2$, we shall also use
$$
\sigma_b^z:=\inf\{n\ge0:d(z,X_n)=b\},
$$
 to denote the first entrance time of
 the sphere of radius $b$ centered at $z$.

For integers $m,k\ge1$, define a stopping time $T_m^k$ by
$$
T_m^k:=\inf\{n\ge0:\#\{x\in\T:\xi(x,n)\ge m\}=k\}.
$$
%The definition of local time gives
Then we have
$$
\{T_m^k\le n\}=\{\#\{x\in\T:\xi(x,n)\ge m\}\ge k\}\in\F_n.
$$

Let $C_m^k$ be the event that $k$ favorite sites occur at local time level $m$, i.e.
\begin{equation}\label{eq:1.8}
\begin{aligned}
C_m^k
&:=\{\exists n\ge0:\#\mathcal{A}(n)=k,\ \xi^*(n)=m\}\\
&=\{T_m^k<T_{m+1}^1\}=\{T_m^k<\infty,\ \xi^*(T_m^k)=m,\ \#\mathcal{A}(T_m^k)=k\}.
\end{aligned}
\end{equation}
In particular, $C_m^k\in\F_{T_{m+1}^1}$.

Throughout of the paper, all logarithms are natural. The proofs of Theorems \ref{thm:1.1}, \ref{thm:1.2} and ~\ref{thm:1.3} will be given in Subsections 2.1, 2.2 and 2.3, respectively.

\subsection{Proof of Theorem~\ref{thm:1.1}}
\label{sec:2}
Throughout this subsection, $0<\alpha<1/2$. The inequality $2\min_{0\le t\le1}(\beta/(2\alpha))^t =\min\{2,\beta/\alpha\}>1$ and
\cite[Theorem~3(i)]{LP1992} imply that $X$ is transient.

Fix $z\in\T$, $i\in\{1,2\}$ and an integer $b\ge2$.
Under $\mathbb{P}_{z_i}$, the walk stays in $\T(z)\setminus\{z\}$ before $H_z$.
For every integer $A\ge1$, set $A':=(A-1)(b-1)$. If $H_z\wedge\sigma_b^z>A'$, i.e. $H_z>A'$ and $\sigma_b^z>A'$, then by the definitions of $H_z$ and $\sigma_b^z$, we know that $0<d(z,X_{A'})\leq b-1$. Using this fact, the Markov property and consecutive steps towards $z$, we get that
 %%and consecutive steps towards $z$ give, with $A':=(A-1)(b-1)$,
$$
\begin{aligned}
\mathbb{P}_{z_i}(H_z\wedge\sigma_b^z>A(b-1))
&=\mathbb{E}_{z_i}\left[\1_{\{H_z\wedge\sigma_b^z>A'\}}
\mathbb{E}_{z_i}\left[\1_{\{H_z\wedge\sigma_b^z>A(b-1)\}}\,\middle|\, \F_{A'}\right]\right]\\
&=\mathbb{E}_{z_i}\left[\1_{\{H_z\wedge\sigma_b^z>A'\}}
\mathbb{P}_{X_{A'}}(H_z\wedge\sigma_b^z>b-1)\right]\\
&\le\mathbb{E}_{z_i}\left[\1_{\{H_z\wedge\sigma_b^z>A'\}}
\left(1-\mathbb{P}_{X_{A'}}(H_z\le b-1)\right)\right]\\
&\le\mathbb{E}_{z_i}\left[\1_{\{H_z\wedge\sigma_b^z>A'\}}
\left(1-\alpha^{d(z,X_{A'})}\right)\right]\\
&\le(1-\alpha^{b-1})\mathbb{P}_{z_i}(H_z\wedge\sigma_b^z>A')\\
&\le\cdots\\
&\le(1-\alpha^{b-1})^A\rightarrow 0\quad \mbox{as}\  A\to\infty.
\end{aligned}
$$
Thus
\begin{equation}\label{eq:2.1}
\mathbb{P}_{z_i}(H_z\wedge\sigma_b^z<\infty)=1.
\end{equation}

Put $q:=\alpha/\beta<1$. The Markov property and $\alpha/q+\beta q=\beta+\alpha=1$,
we have, for every $n\ge0$,
$$
\begin{aligned}
\mathbb{E}_{z_i} \left[q^{d(z,X_{(n+1)\wedge H_z\wedge\sigma_b^z})}\,\middle|\,\F_n \right]
&=\1_{\{H_z\wedge\sigma_b^z\le n\}}q^{d(z,X_{n\wedge H_z\wedge\sigma_b^z})}
+\1_{\{n<H_z\wedge\sigma_b^z\}}\mathbb{E}_{z_i}\left[q^{d(z,X_{n+1})}\,\middle|\,\F_n \right]\\
&=\1_{\{H_z\wedge\sigma_b^z\le n\}} q^{d(z,X_{n\wedge H_z\wedge\sigma_b^z})}
+\1_{\{n<H_z\wedge\sigma_b^z\}} \left(\alpha q^{d(z,X_n)-1}+\beta q^{d(z,X_n)+1}\right)\\
&=\1_{\{H_z\wedge\sigma_b^z\le n\}}q^{d(z,X_{n\wedge H_z\wedge\sigma_b^z})}
+\1_{\{n<H_z\wedge\sigma_b^z\}} q^{d(z,X_n)}\left(\frac{\alpha}{q}+\beta q\right)\\
&=q^{d(z,X_{n\wedge H_z\wedge\sigma_b^z})} \quad\mathbb{P}_{z_i}\text{-a.s.}.
\end{aligned}
$$
Together with
$q^b\le q^{d(z,X_{n\wedge H_z\wedge\sigma_b^z})}\le1$,
this shows that $(q^{d(z,X_{n\wedge H_z\wedge\sigma_b^z})})_{n\ge0}$ is a bounded martingale under $\mathbb{P}_{z_i}$. The martingale property, bounded convergence and \eqref{eq:2.1} give
$$
\begin{aligned}
q
&=\mathbb{E}_{z_i}\left[q^{d(z,X_0)}\right]
=\lim_{n\to\infty}\mathbb{E}_{z_i}\left[\mathbb{E}_{z_i}\left[q^{d(z,X_{n\wedge H_z\wedge\sigma_b^z})} \,\middle|\,\F_0\right]\right]\\
&=\lim_{n\to\infty}
\mathbb{E}_{z_i}\left[q^{d(z,X_{n\wedge H_z\wedge\sigma_b^z})}\right]
=\mathbb{E}_{z_i}\left[q^{d(z,X_{H_z\wedge\sigma_b^z})}\right]\\
&=\mathbb{P}_{z_i}(H_z<\sigma_b^z)+q^b\mathbb{P}_{z_i}(\sigma_b^z\leq H_z)
=q^b+(1-q^b)\mathbb{P}_{z_i}(H_z<\sigma_b^z).
\end{aligned}
$$
As $\{H_z<\sigma_b^z\}\uparrow\{H_z<\infty\}$ when $b\to\infty$, we obtain
\begin{equation}\label{eq:2.2}
\mathbb{P}_{z_i}(H_z<\infty)
=\lim_{b\to\infty}\mathbb{P}_{z_i}(H_z<\sigma_b^z)
=\lim_{b\to\infty}\frac{q-q^b}{1-q^b}=q.
\end{equation}

\begin{lemma}\label{lem:2.1}
Almost surely, $T_m^j<\infty$ for all integers $m,j\ge1$.
\end{lemma}

\begin{proof}
Fix $m,j\ge1$ and put $L:=2mj$.
For each $z\in\T$, choose vertices  $z^{(0)}=z,z^{(1)},\ldots,z^{(j)}$ with $\overleftarrow{z^{(s+1)}}=z^{(s)}$ for $0\le s<j$.
For $n\ge0$, on $\{X_n=z\}$, if the walk follows the path
$$
(z^{(0)},z^{(1)},\ldots,z^{(j)},z^{(j-1)},\ldots,z^{(0)})
$$
$m$ times consecutively during the next $L$ steps, then
$$
\xi(z^{(s)},n+L)-\xi(z^{(s)},n)\ge m, \quad 1\le s\le j,
$$
and hence $T_m^j\le n+L$.  By  Markov property and \eqref{eq:1.1}, we have
$$
\begin{aligned}
\Pbb(T_m^j\le n+L\mid X_n=z)
&\ge\Pbb\left(\bigcap_{r=0}^{m-1} \left\{(X_{n+2rj+s})_{s=0}^{2j}=(z^{(0)},\ldots,z^{(j)},z^{(j-1)},\ldots,z^{(0)})
\right\}\,\middle|\,X_n=z \right)\\
&=\prod_{r=0}^{m-1}
\left[\prod_{s=0}^{j-1}P(z^{(s)},z^{(s+1)})\prod_{s=0}^{j-1}P(z^{(s+1)},z^{(s)}) \right]\\
&=\left[\prod_{s=0}^{j-1}P(z^{(s)},z^{(s+1)})P(z^{(s+1)},z^{(s)})\right]^m
\ge\left(\frac{\alpha\beta}{2}\right)^{mj}.
\end{aligned}
$$
It follows that
$$
\begin{aligned}
\Pbb(T_m^j\le n+L\mid\F_n)=\Pbb(T_m^j\le n+L\mid X_n )\ge\left(\frac{\alpha\beta}{2}\right)^{mj}\ \mbox{a.s.}.
\end{aligned}
$$
Successive conditioning yields, for every $r\ge0$,
$$
\begin{aligned}
\Pbb(T_m^j>(r+1)L)
&=\Ebb\left[\1_{\{T_m^j>rL\}}
\Ebb\left[\1_{\{T_m^j>(r+1)L\}}\,\middle|\,\F_{rL}\right]\right]\\
&=\Ebb\left[\1_{\{T_m^j>rL\}}
\left(1-\Pbb(T_m^j\le(r+1)L\mid\F_{rL})\right)\right]\\
&\le\left(1-\left({\alpha\beta/2}\right)^{mj}\right)
\Ebb\left[\1_{\{T_m^j>rL\}}\right]
\le
\left(1-\left({\alpha\beta/2}\right)^{mj}\right)^{r+1}\Pbb(T_m^j>0)\\
&\le\left(1-\left({\alpha\beta/2}\right)^{mj}\right)^{r+1}
\rightarrow0\quad \mbox{as}\ r\to\infty.
\end{aligned}
$$
Thus, almost surely, $T_m^j<\infty$ for all integers $m,j\ge1$. The proof is complete.
\end{proof}

Set $p:=(1-2\alpha)/2$.

\begin{proof}[Proof of Theorem~\ref{thm:1.1}]

Fix $k\ge1$. For each $m\ge1$, let $\widetilde{C}_m^1:=\Omega$ and define
$$
\widetilde{C}_m^j:= \left\{ T_m^j<\infty,\ d(o,X_n)>d(o,X_{T_m^{j-1}}), \forall n\in \left(T_m^{j-1}, T_m^j\right] \right\}, \quad 2\le j\le k.
$$
For $2\le j\le k$ and $z\in\T$, by Lemma~\ref{lem:2.1} and the strong Markov property, we have
\begin{align*}
\Pbb(\widetilde{C}_m^j\mid X_{T_m^{j-1}}=z)
&\ge\Pbb\left(d(o,X_{T_m^{j-1}+n})>d(o,X_{T_m^{j-1}}),\ \forall n\ge1 \,\middle|\, X_{T_m^{j-1}}=z\right)\\
&=\mathbb{P}_z\left(d(o,X_n)>d(o,z),\ \forall n\ge1\right)
=\sum_{i=1}^2P(z,z_i)\mathbb{P}_{z_i}(H_z=\infty)\\
&\overset{\eqref{eq:2.2}}{=} (1-q)\sum_{i=1}^2P(z,z_i)\geq \beta(1-q)\\
&=\beta(1-\alpha/\beta)=\beta-\alpha=1-2\alpha=2p\geq p.
\end{align*}
It follows that
\begin{equation}\label{eq:2.3}
\begin{aligned}
\Pbb(\widetilde{C}_m^j\mid\F_{T_m^{j-1}})=\Pbb(\widetilde{C}_m^j\mid X_{T_m^{j-1}})\ge p \quad\Pbb\text{-a.s.}.
\end{aligned}
\end{equation}
Using $\widetilde{C}_m^j\in\F_{T_m^j}$ and $\bigcap_{i=1}^k\widetilde{C}_m^i\subseteq C_m^k$ almost surely, successive conditioning gives, for $k\ge2$,
\begin{equation}\label{eq:2.4}
\begin{aligned}
\Pbb(C_m^k\mid\F_{T_m^1})
&\ge\Pbb\left( \bigcap_{i=1}^k\widetilde{C}_m^i\,\middle|\,\F_{T_m^1} \right)
=\Ebb\left[\1_{\cap_{i=1}^{k-1}\widetilde{C}_m^i}
\Pbb(\widetilde{C}_m^k\mid\F_{T_m^{k-1}})\,\middle|\,\F_{T_m^1}\right]\\
&\overset{\eqref{eq:2.3}}{\ge}p\,\Pbb\left( \bigcap_{i=1}^{k-1}\widetilde{C}_m^i\,\middle|\,\F_{T_m^1}\right)
\ge p^{k-1}\quad\Pbb\text{-a.s.}.
\end{aligned}
\end{equation}
For $k=1$, Lemma~\ref{lem:2.1} and \eqref{eq:1.8} give $\Pbb(C_m^1)=1$.
%%so the same lower bound holds.
It follows that
$$
\Pbb(C_m^1\mid\F_{T_m^1})=1=p^{1-1}\quad\Pbb\text{-a.s.}.
$$

Fix an integer $N\ge0$ and note that $T_m^1\ge m-1>N$ for $m\ge N+2$.
Conditional continuity from above and the tower property give
\begin{equation}\label{eq:2.5}
\begin{aligned}
\Pbb\left(C_m^k\ \mathrm{i.o.}\mid\F_N\right)
&=\lim_{r\to\infty}\Pbb\left(\bigcup_{m\ge r}C_m^k\,\middle|\,\F_N\right)
\ge\limsup_{m\to\infty}\Pbb(C_m^k\mid\F_N)\\
&=\limsup_{m\to\infty}\Ebb\left[\Pbb(C_m^k\mid\F_{T_m^1})\,\middle|\,\F_N\right]
\overset{\eqref{eq:2.4}}{\ge}
p^{k-1}\quad\Pbb\text{-a.s.}.
\end{aligned}
\end{equation}
As $\{C_m^k\ \mathrm{i.o.}\}\in\F_\infty$, \eqref{eq:2.5} and L\'evy's zero-one law
\cite[Theorem~4.6.9]{D2019} give
$$
\1_{\{C_m^k\ \mathrm{i.o.}\}}
=\lim_{N\to\infty}\Pbb\left(C_m^k\ \mathrm{i.o.}\mid\F_N\right)
\ge p^{k-1}>0 \quad\Pbb\text{-a.s.}.
$$
By \eqref{eq:1.8} and $T_m^k\ge m-1$,
$$
1=\Pbb(C_m^k\ \mathrm{i.o.}) \le\Pbb(\#\mathcal{A}(n)=k\ \mathrm{i.o.})\le1.
$$
Hence (\ref{eq:1.3}) holds. The proof is  complete.
\end{proof}

\subsection{Proof of Theorem~\ref{thm:1.2}}\label{sec:3}

Throughout this section, $\alpha=1/2$. We apply the localization theorem of Chen et al. \cite{CRH2018} to the traces on $\T(o_1)$ and $\T(o_2)$, each with $o$ as its added parent.
%This excludes all vertices of depth at least two from the favorite set eventually. Following their local-time difference argument, we compare the local times of $o_1,o_2$ with that of $o$ at successive returns to $o$. The two differences form an irreducible, aperiodic random walk on $\Z^2$ with mean-zero increments and finite second moment. Its recurrence~\cite{LL2010} yields infinitely many simultaneous ties at $o,o_1,o_2$.
%
%-----------------------

Now the random walk $X$ is recurrent by \cite[Theorem~3(ii)]{LP1992}.
By recurrence and irreducibility, almost surely every vertex is visited infinitely often, and we have
$$
\tau_j<\infty,\ \tau_j\uparrow\infty\quad \text{a.s.},\ \mbox{and}\
\xi(o,\tau_j)=j+1, \forall j\ge 0.
$$

For $z\in\{o_1,o_2\}$, retain every visit to $\T(z)$ and every
return from $z$ to $o$ by defining
$$
s_0^z:=H_z,\quad
s_{r+1}^z:=\inf\left\{n>s_r^z:
X_n\in\T(z)\ \text{or}\ (X_{n-1},X_n)=(z,o)
\right\},\quad \forall r\ge0.
$$
By recurrence, we have  $\Pbb\left(s_r^z<\infty,\forall r\ge0\right)=1.$ Set
$$
\bar X_r^z:=X_{s_r^z},\quad \forall r\ge0.
$$
Then $\bar X_0^z=z$, and on $\{\bar X_r^z=o\}$,
$$
s_{r+1}^z=\inf\{n>s_r^z:X_n=z\},\quad
\bar X_{r+1}^z=X_{s_{r+1}^z}=z.
$$
The strong Markov property of $X$ shows that $\bar X^z$ is a Markov chain on $\T(z)\cup\{o\}$ with transition kernel
$$
\begin{aligned}
&\bar{P}^z(x,\overleftarrow x)=\frac{1}{2},\quad
\bar{P}^z(x,x_1)=\bar{P}^z(x,x_2)=\frac14, \quad \forall x\in\T(z),\\
&\bar{P}^z(o,z)=1.
\end{aligned}
$$
Then the Markov chains $\bar{X}^{o_1}$ and $\bar{X}^{o_2}$ are random walks on $\T(o_1)\cup \{o\}$ and $\T(o_2)\cup \{o\}$, respectively, where $o$ is the added parent of their root.

For $x\in\T(z)$ and integers $r\ge0$, define
$$
L_r^z(x):=\sum_{s=1}^r\1_{\{\bar{X}_s^z=x\}}.
$$
For $n\ge H_z$, the last retained visit up to time $n$ has index
$$
r_z(n):=\sum_{s=1}^n\left(\1_{\{X_s\in\T(z)\}}+\1_{\{X_{s-1}=z,\ X_s=o\}}\right)-1.
$$
By the above construction and $\bar{X}_0^z=z$, we have
\begin{equation}\label{eq:3.1}
L_{r_z(n)}^z(x)
=\sum_{s=H_z+1}^n\1_{\{X_s=x\}}
=\xi(x,n)-\1_{\{x=z\}},\quad x\in\T(z).
\end{equation}

\begin{lemma}\label{lem:3.1}
Almost surely, for all sufficiently large $n$,
\begin{equation}\label{eq:3.2}
\mathcal{A}(n)\subseteq\{o,o_1,o_2\}.
\end{equation}
\end{lemma}

\begin{proof}
Fix any $i\in\{1,2\}$.
For $\bar X^{o_i}$, the set defined in \cite[(2.2)]{CRH2018} is
$
\operatorname*{arg\,min}_{x\in\T(o_i)}\left((d(o_i,x)-1)\log2\right)=\{o_i\}.
$
By \cite[Theorem~1.1(i)]{CRH2018}, we get that almost surely, for all sufficiently large $r$,
\begin{equation}\label{eq:3.3}
\max_{x\in\T(o_i)\setminus\{o_i\}}L_r^{o_i}(x)<L_r^{o_i}(o_i).
\end{equation}
By recurrence, $r_{o_i}(n)\ge\xi(o_i,n)-1\to\infty~\Pbb\text{-a.s.}$
By \eqref{eq:3.1} and \eqref{eq:3.3}, we get that almost surely, for all sufficiently large $n$,
$$
\max_{x\in\T(o_i)\setminus\{o_i\}}\xi(x,n)
=\max_{x\in\T(o_i)\setminus\{o_i\}}L_{r_{o_i}(n)}^{o_i}(x)
<L_{r_{o_i}(n)}^{o_i}(o_i)
=\xi(o_i,n)-1
<\xi(o_i,n),
$$
which implies  \eqref{eq:3.2}. The proof is complete.
\end{proof}

Define
$$
Y_j:=\left(\xi(o_1,\tau_j)-(j+1),\ \xi(o_2,\tau_j)-(j+1)\right),\quad \forall j\ge0,
$$
and
$$
\bar{Y}_j:=Y_j-Y_{j-1}
=\left(\xi(o_1,\tau_j)-\xi(o_1,\tau_{j-1})-1,\ \xi(o_2,\tau_j)-\xi(o_2,\tau_{j-1})-1\right),\quad \forall j\ge1,
$$
where for $i=1,2$, $\xi(o_i,\tau_j)-\xi(o_i,\tau_{j-1})$ denotes the number of visits to $o_i$ during the $j$th excursion.
%
%For $i=1,2$, the $i$th component of $\bar Y_j$ counts the visits to $o_i$ during the $j$th excursion, minus one for the return to $o$.

\begin{proof}[Proof of Theorem~\ref{thm:1.2}]
We follow the local time difference argument in \cite[Section~5.3]{CRH2018}, using excursions from $o$.
The recurrence and the strong Markov property imply that the increments $(\bar{Y}_j)_{j\ge1}$ are i.i.d., with distribution given, for $\ell\ge1$, by
\begin{equation}\label{eq:3.4}
\begin{aligned}
&~~~~\Pbb\left(\bar{Y}_1=(\ell-1,-1)\right)
=\Pbb\left(\bar{Y}_1=(-1,\ell-1)\right)\\
&=\Pbb\left(X_1=o_1,\ \sum_{s=1}^{\tau_1-1}\1_{\{X_s=o_1\}}=\ell\right)\\
&=P(o,o_1)\left[\sum_{x:\overleftarrow x=o_1}
P(o_1,x)\mathbb{P}_x(H_{o_1}<\infty)\right]^{\ell-1}P(o_1,o)\\
&=P(o,o_1)\left(1-P(o_1,o)\right)^{\ell-1}P(o_1,o)
=\frac{1}{2}\left(\frac{1}{2}\right)^{\ell-1}\frac{1}{2} =2^{-\ell-1}.
\end{aligned}
\end{equation}
Thus $Y$ is a random walk on $\Z^2$ started at $(-1,-1)$, and \eqref{eq:3.4} gives
\begin{equation}\label{eq:3.5}
\begin{aligned}
\Ebb[\bar{Y}_1]
&=\sum_{\ell\ge1}2^{-\ell-1}\bigl((\ell-1,-1)+(-1,\ell-1)\bigr)
=\sum_{\ell\ge1}2^{-\ell-1}(\ell-2,\ell-2)=(0,0),\\
\Ebb[|\bar{Y}_1|^2]
&=\sum_{\ell\ge1}2^{-\ell}\left((\ell-1)^2+1\right)
=\sum_{\ell\ge1}\ell^2 2^{-\ell}-2\sum_{\ell\ge1}\ell 2^{-\ell} +2\sum_{\ell\ge1}2^{-\ell}\\
&=6-2\cdot2+2\cdot1=4<\infty.
\end{aligned}
\end{equation}

The independence and \eqref{eq:3.4} give
$$
\begin{aligned}
\Pbb\left(\bar{Y}_1=(-1,0)\right)
&=\Pbb\left(\bar{Y}_1=(0,-1)\right)=2^{-2}>0,\\
\Pbb\left(\bar{Y}_1+\bar{Y}_2=(1,0)\right)
&=\Pbb\left(\bar{Y}_1+\bar{Y}_2=(0,1)\right)
\ge\Pbb\left(\bar{Y}_1=(2,-1),\ \bar{Y}_2=(-1,1)\right)=2^{-7}>0.
\end{aligned}
$$
Each displacement $(\pm1,0)$ and $(0,\pm1)$ can be realized in one or two steps with positive probability, proving irreducibility of $Y$ on $\Z^2$.
Moreover,
$$
\begin{aligned}
\Pbb\left(\bar{Y}_1+\bar{Y}_2=(0,0)\right)
&\ge\Pbb\left(\bar{Y}_1=(1,-1),\ \bar{Y}_2=(-1,1)\right)=2^{-6}>0,\\
\Pbb\left(\bar{Y}_1+\bar{Y}_2+\bar{Y}_3=(0,0)\right)
&\ge\Pbb\left(\bar{Y}_1=(2,-1),\ \bar{Y}_2=(-1,1),\ \bar{Y}_3=(-1,0)\right)=2^{-9}>0.
\end{aligned}
$$
The period of $Y$ divides both $2$ and $3$, so $Y$ is aperiodic.
It follows from \eqref{eq:3.5} and \cite[Theorem~4.1.1]{LL2010} that $Y$ is recurrent.

The Markov property and \cite[Theorem~1.5.7]{N1997}  give, for every integer $m\ge0$,
$$
\Pbb\left(\exists j>m:Y_j=(0,0)\,\middle|\,Y_m\right)
=1\quad\Pbb\text{-a.s.}.
$$
Continuity from above yields
\begin{equation}\label{eq:3.6}
\begin{aligned}
\Pbb\left(Y_j=(0,0)\ \mathrm{i.o.}\right)
&=\lim_{m\to\infty}\Pbb\left(\exists j>m:Y_j=(0,0)\right)\\
&=\lim_{m\to\infty}
\Ebb\left[\Pbb\left(\exists j>m:Y_j=(0,0)\,\middle|\,Y_m\right)\right]
=1.
\end{aligned}
\end{equation}
As $\tau_j\uparrow\infty$ and $\xi(o,\tau_j)=j+1$, Lemma~\ref{lem:3.1} gives, almost surely, for all sufficiently large $j$,
$$
Y_j=(0,0)
\Longleftrightarrow
\xi(o,\tau_j)=\xi(o_1,\tau_j)=\xi(o_2,\tau_j)=j+1
\Longleftrightarrow
\mathcal{A}(\tau_j)=\{o,o_1,o_2\}.
$$
Equation \eqref{eq:3.6} then yields
$$
1
=\Pbb\left(Y_j=(0,0)\ \mathrm{i.o.}\right)
=\Pbb\left(\mathcal{A}(\tau_j)=\{o,o_1,o_2\}\ \mathrm{i.o.}\right)
\le\Pbb\left(\mathcal{A}(n)=\{o,o_1,o_2\}\ \mathrm{i.o.}\right)
\le1.
$$
Together with \eqref{eq:3.2}, this proves
$$
\limsup_{n\to\infty}\#\mathcal{A}(n)=3\quad\Pbb\text{-a.s.}.
$$
The proof is complete.
\end{proof}

\smallskip

\begin{remark}\label{rem:3.2}
The results of Chen et al.~\cite{CRH2018} do not apply directly to our reflecting root model. For $A_1=A_2=1/2$, their model has an additional parent
$\overleftarrow o$, with
$$
\hat{P}(o,\overleftarrow o)=\frac{1}{2},\quad
\hat{P}(o,o_i)=\frac14,\quad
\hat{P}(\overleftarrow o,o)=1,\quad i=1,2.
$$
Our model has no additional parent and, at $\alpha=1/2$,
$$
P(o,o_i)=\frac{1}{2},\quad
P(o_i,o)=\hat{P}(o_i,o)=\frac{1}{2},\quad i=1,2.
$$
The kernels agree away from $o$, and their favorite set excludes $\overleftarrow o$.
Applying their localization theorem to $\bar X^{o_1}$ and $\bar X^{o_2}$ gives $\mathcal{A}(n)\subseteq\{o,o_1,o_2\}$ eventually, almost surely. The local time comparison through $Y$ gives
$$
\Pbb\left(\mathcal{A}(\tau_j)=\{o,o_1,o_2\}\ \mathrm{i.o.}\right)
=\Pbb(Y_j=(0,0)\ \mathrm{i.o.})=1.
$$
For $1/2<\alpha\le1$, the equality required in
\cite[(1.1)]{CRH2018} fails:
$$
\sum_{i=1}^2\frac{P(x,x_i)}{P(x,\overleftarrow x)}
=\frac{\beta}{\alpha}
=\frac{1-\alpha}{\alpha}<1,\qquad \forall x\ne o.
$$
Their results therefore do not cover our positive recurrent regime.
\end{remark}

\subsection{Proof of Theorem~\ref{thm:1.3}}\label{sec:4}

\begin{proof}[Proof of Theorem~\ref{thm:1.3}]
Note that $1/2<\alpha<1$. The inequality
$2\min_{0\le t\le1}\left(\frac{\beta}{2\alpha}\right)^t=\frac{\beta}{\alpha}<1$
and \cite[Theorem~3(iii)]{LP1992} imply that $X$ is positive recurrent. Let $\pi$ denote the unique invariant distribution of $X$.
Detailed balance and \eqref{eq:1.1} give, for $i=1,2$ and any $x\ne o$,
$$
\pi(o_i)=\pi(o)\frac{P(o,o_i)}{P(o_i,o)}=\frac{\pi(o)}{2\alpha},\quad
\pi(x_i)=\pi(x)\frac{P(x,x_i)}{P(x_i,x)}=\frac{\beta}{2\alpha}\pi(x).
$$
Iteration gives
$
\pi(x)=\frac{\pi(o)}{2\alpha}\left(\frac{\beta}{2\alpha}\right)^{d(o,x)-1}, \forall x\ne o.
$
Using $\beta/\alpha<1$ and $\#\{x\in\T:d(o,x)=r\}=2^r$, normalization gives
$$
\begin{aligned}
1
&=\sum_{x\in\T}\pi(x)
=\pi(o)+\frac{\pi(o)}{2\alpha}\sum_{r\ge1}2^r\left(\frac{\beta}{2\alpha}\right)^{r-1}\\
&=\pi(o)\left(1+\frac1\alpha \sum_{r\ge0}\left(\frac{\beta}{\alpha}\right)^r\right)
=\pi(o)\left(1+\frac1{\alpha-\beta}\right)
=\pi(o)\frac{2\alpha}{2\alpha-1}.
\end{aligned}
$$
Consequently,
$$
\pi(o)=\frac{2\alpha-1}{2\alpha},\quad
\pi(x)=\frac{\pi(o)}{2\alpha}\left(\frac{\beta}{2\alpha}\right)^{d(o,x)-1},
\quad \forall x\ne o.
$$

Put $\mu_n(x):=\xi(x,n)/(n+1)$. The ergodic theorem \cite[Theorem~1.10.2]{N1997} and the countability of $\T$ give
$$
\Pbb\left( \lim_{n\to\infty}\mu_n(x)=\pi(x) \text{ for every }x\in\T\right)=1.
$$
By the definition of $\mu_n$ and the normalization of $\pi$,
$$
\sum_{x\in\T}\mu_n(x)
=\frac1{n+1}\sum_{x\in\T}\xi(x,n)
=\frac1{n+1}\sum_{s=0}^n\sum_{x\in\T}\1_{\{X_s=x\}}
=1 =\sum_{x\in\T}\pi(x).
$$
Dominated convergence gives, almost surely,
$$
\begin{aligned}
\sup_{x\in\T}|\mu_n(x)-\pi(x)|
&\le\sum_{x\in\T}|\mu_n(x)-\pi(x)|
=\sum_{x\in\T}\left(\mu_n(x)+\pi(x)-2\min\{\mu_n(x),\pi(x)\}\right)\\
&=2-2\sum_{x\in\T}\min\{\mu_n(x),\pi(x)\}
\rightarrow 0\quad \mbox{as}\ n\to\infty.
\end{aligned}
$$
The formula for $\pi$ gives
$\sup_{x\ne o}\pi(x)=\pi(o_1)=\pi(o_2)=\frac{\pi(o)}{2\alpha}$.
Thus $o$ is the unique maximizer of $\pi$, with
$$
\delta:=\pi(o)-\sup_{x\ne o}\pi(x)
=\pi(o)\left(1-\frac1{2\alpha}\right)=\frac{(2\alpha-1)^2}{4\alpha^2}>0.
$$
Combining these bounds, we obtain, almost surely,
$$
\begin{aligned}
\left|\frac{\xi(o,n)-\max_{x\ne o}\xi(x,n)}{n+1}-\delta\right|&=
\left|\mu_n(o)-\sup_{x\ne o}\mu_n(x)-\pi(o)+\sup_{x\ne o}\pi(x)\right|\\
&\le |\mu_n(o)-\pi(o)|+\sup_{x\ne o}|\mu_n(x)-\pi(x)|\\
&\le 2\sup_{x\in\T}|\mu_n(x)-\pi(x)|\to 0\quad \mbox{as}\  n\to\infty.
\end{aligned}
$$
The positivity of $\delta$ implies that, almost surely, for all sufficiently large $n$,
$$
\xi(o,n)>\max_{x\ne o}\xi(x,n),\quad
\mathcal{A}(n)=\{o\},\quad \xi^*(n)=\xi(o,n).
$$
This proves \eqref{eq:1.6}, and
$$
\lim_{n\to\infty}\#\mathcal{A}(n)=1,\quad
\lim_{n\to\infty}\frac{\xi^*(n)}n
=\lim_{n\to\infty}\frac{n+1}{n}\mu_n(o)
=\frac{2\alpha-1}{2\alpha}\quad\Pbb\text{-a.s.}.
$$

If $\alpha=1$, the walk alternates between $o$ and its children, both of which are visited almost surely. Thereafter,
$$
\max_{x\ne o}\xi(x,n)
\le\left\lceil\frac n2\right\rceil-1
<\left\lfloor\frac n2\right\rfloor+1
=\xi(o,n).
$$
Hence $\mathcal{A}(n)=\{o\}$ eventually and $\xi^*(n)/n\to1/2$ almost surely, proving
\eqref{eq:1.6} and \eqref{eq:1.7}. The proof is complete.
\end{proof}

\medskip

 \noindent {\bf\large Acknowledgments}\quad  This work was supported by
 National Natural Science Foundation of China (Grant No. 12171335).

\medskip

\noindent {\bf Statement on AI use}\quad The completion of this paper benefited from discussions with commercial large language models.
We take full responsibility for the mathematics and the text.

\end{document}